\documentclass[11pt]{article}
\usepackage[margin=1in]{geometry}
\usepackage{amsmath,amssymb,amsthm,mathtools}
\usepackage{booktabs,array,microtype,needspace}
\usepackage[T1]{fontenc}
\usepackage{lmodern}
\usepackage{xcolor}
\usepackage{tikz}
\usetikzlibrary{arrows.meta,positioning}
\usepackage[hidelinks]{hyperref}
\newtheorem{theorem}{Theorem}[section]
\newtheorem{lemma}[theorem]{Lemma}
\newtheorem{corollary}[theorem]{Corollary}
\newtheorem{proposition}[theorem]{Proposition}
\theoremstyle{definition}
\newtheorem{definition}[theorem]{Definition}
\newtheorem{example}[theorem]{Example}

\theoremstyle{remark}
\newtheorem{remark}[theorem]{Remark}

\newcommand{\Z}{\mathbb Z}
\newcommand{\NN}{\mathbb N_0}
\newcommand{\mex}{\operatorname{mex}}

\newcommand{\lcm}{\operatorname{lcm}}
\newcommand{\ind}{\mathbf 1}

\newcommand{\pp}{p_{\mathrm G}}
\newcommand{\mug}{\mu_{\mathrm G}}
\newcommand{\xor}{\mathbin{\oplus}}

\title{Equality of Outcome and Grundy Periods\\ in Three-Move Subtraction Games}
\author{Richard M. Low\\[3pt]
  \normalsize Department of Mathematics and Statistics\\
  \normalsize San Jose State University\\
  \normalsize San Jose, CA 95192, USA\\[2pt]
  \small\texttt{richard.low@sjsu.edu}}

\date{}
\begin{document}
\maketitle

\begin{abstract}
A subtraction game produces two eventually periodic sequences: its Sprague--Grundy sequence and the simpler sequence recording winning and losing positions. Can forgetting the positive Grundy labels shorten the least eventual period? Ho conjectured in 2012 that the periods always agree. Although four-move counterexamples are known, we prove that equality holds for every ordinary game with at most three moves, even when the sequences have positive and different preperiods. The proof explains this rigidity: each sufficiently late Grundy value can be recovered from a bounded window of outcomes, whose length depends only on the moves. We also obtain a bound on the difference between the preperiods. The three-move threshold is sharp.
\end{abstract}
\section{A surprising equality of periods}
Imagine a heap of tokens. Two players take turns removing one, two, or three tokens; the player unable to move loses. With zero tokens, the player to move loses; with one, two, or three tokens, the player can win immediately. With four tokens, every move leaves a winning position. The pattern continues: the losing heaps are precisely the multiples of four.

There is a richer way to label these positions. Give each heap size $n$ a Sprague--Grundy value, namely the least nonnegative integer not among the labels of positions reachable in one move. Starting with zero, this produces $0,1,2,3,0,1,2,3,\ldots$. The two rows in Figure~\ref{fig:opening} describe the same game at different levels of detail.
\begin{figure}[htbp]
\centering
\begin{tikzpicture}[every node/.style={font=\small}]
\node[anchor=east] at (-.4,1.25) {Grundy};
\node[anchor=east] at (-.4,.5) {Outcome};
\foreach \i in {0,...,11}{
\pgfmathtruncatemacro{\v}{mod(\i,4)}
\node[font=\scriptsize] at (.54*\i,1.9) {\i};
\node[draw,fill=black!8,minimum width=5mm,minimum height=5mm] at (.54*\i,1.25) {$\v$};
\ifnum\v=0 \node[draw,fill=black!15,minimum width=5mm,minimum height=5mm] at (.54*\i,.5) {$P$};\else \node[draw,minimum width=5mm,minimum height=5mm] at (.54*\i,.5) {$N$};\fi}
\foreach \i in {1,2}{\draw[dashed,gray] (2.16*\i-.27,.12)--(2.16*\i-.27,1.65);}
\end{tikzpicture}
\caption{For moves $1,2,3$, the richer Grundy sequence and the losing/winning sequence ($P/N$) both have period four.}\label{fig:opening}
\end{figure}
Why distinguish winning positions from one another? Grundy values describe what happens when games are combined: the value of a disjunctive sum is the bitwise exclusive OR of the component values {\cite[Vol.~1]{winning}}. A winning position of value one combined with a heap of value one becomes losing ($1\mathbin{\oplus}1=0$); a position of value two combined with that same heap remains winning ($2\mathbin{\oplus}1=3$). Thus knowing the outcome of an individual heap loses genuine information.

For an arbitrary periodic word, identifying symbols can shorten its least period. For instance, $(0102)^\infty$ has least period four, but identifying the positive symbols with $N$ and zero with $P$ gives $(PN)^\infty$, of least period two. Can this phenomenon occur in a subtraction game?

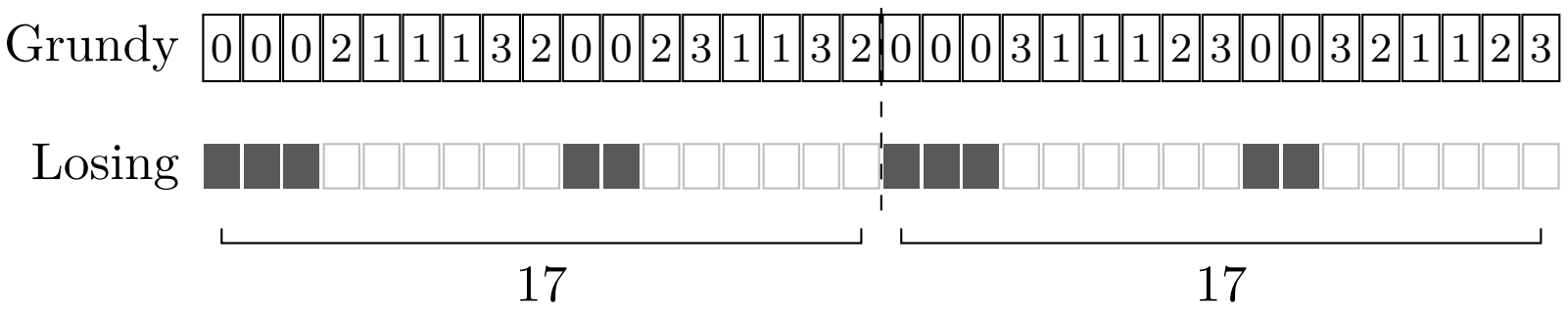
\begin{figure}[htbp]
\centering
\begin{tikzpicture}[every node/.style={font=\small}]
\node[anchor=east] at (-.15,1.2) {Grundy};\node[anchor=east] at (-.15,.4) {Losing};
\foreach \v[count=\i from 0] in {0,0,0,2,1,1,1,3,2,0,0,2,3,1,1,3,2,0,0,0,3,1,1,1,2,3,0,0,3,2,1,1,2,3}{
\node[draw,inner sep=0pt,minimum width=2.5mm,minimum height=4.5mm,font=\scriptsize] at (.27*\i,1.2) {\v};
\ifnum\v=0 \fill[black!65] (.27*\i-.12,.25) rectangle (.27*\i+.12,.55);\else \draw[gray!50] (.27*\i-.12,.25) rectangle (.27*\i+.12,.55);\fi}
\draw[dashed] (4.455,.1)--(4.455,1.52);
\draw (0,-.02)--(0,-.12)--(4.32,-.12)--(4.32,-.02);\draw (4.59,-.02)--(4.59,-.12)--(8.91,-.12)--(8.91,-.02);
\node at (2.16,-.4) {17};\node at (6.75,-.4) {17};
\end{tikzpicture}
\caption{A four-move counterexample: the black cells mark losing positions. The two halves have identical losing patterns but different Grundy labels. The displayed block is in the eventual periodic region.}\label{fig:fourintro}
\end{figure}

It can. For the four moves $4,6,11,14$, the eventual Grundy period is 34 but the eventual outcome period is 17 (Figure~\ref{fig:fourintro}). This example appears in the account of Flammenkamp's 1997 work \cite{flammenkamp} given by Larsson and Saha \cite[p.~33]{larssonsaha}; Ho also reports it in 2014, crediting Cairns with finding counterexamples \cite{horeport}. Appendix~\ref{app:counter} gives a finite verification. Remarkably, three moves never permit this phenomenon.

{Ho formulated the general period-equality conjecture in the first version of his 2012 preprint \cite[Conjecture~2, p.~18]{hoconj} and later reported its failure \cite{horeport}. The four-move example suggests a more precise question: how many moves are needed before the periods can differ?}

\begin{theorem}[Main theorem]\label{thm:main}
For every ordinary normal-play subtraction game with at most three moves, the least eventual Grundy period equals the least eventual outcome period. This universal threshold is sharp: it fails for four moves.
\end{theorem}
{This result extends Manabe's equality theorem for purely periodic three-move games \cite{manabe} to arbitrary ordinary initial conditions, including games with positive and unequal preperiods. To our knowledge, this unrestricted equality has not previously been established. Manabe's classification and backward-chain reconstruction \cite[Section~6]{manabe}, together with the higher-value descriptions of Larsson and Manabe in the primitive quadratic additive regime \cite{larssonmanabe}, provide closely related perspectives; Moriwaki \cite{moriwaki} studies pure periodicity with continuous parameters.}

The study of subtraction-game periods goes back to Golomb \cite{golomb}; classical pairing and two-move results are discussed in \cite{ferguson,winning,ho}. Long periods were investigated by Alth\"ofer and B\"ultermann \cite{althoefer}. The problem of determining three-move periods motivates Ward's conjecture \cite{ward}, the computations in \cite{benesh}, and Zhang's study of adjoining a move \cite{zhang}.

A related direction is to compare outcome and Grundy sequences. Mikl\'os and Post \cite{miklospost} study outcome sequences for ordinary games and games with prescribed seeds, while Lomi\v{c} \cite[Section~4.1.0.1]{lomic} investigates period ratios, including constructions for infinite subtraction sets. Our focus is not on computing the period but on explaining why the two periods coincide under ordinary initialization.

\paragraph{The rules and notation.}
A finite nonempty set ${S}$ of positive integers specifies the legal moves. The ordinary game starts at a heap of $n\in\NN=\{0,1,2,\ldots\}$ tokens. There is no pass. Its Grundy function is
\begin{equation}\label{eq:mex}
 g_{{S}}(n)=\mex\{g_{{S}}(n-s):s\in {S},\ s\le n\},
\end{equation}
where $\mex$ denotes the least missing nonnegative integer, including $\mex\varnothing=0$. A position is losing exactly when its value is zero, and all labels lie between zero and $|{S}|$. The last $\max {S}$ labels determine the next one once every move is legal; the finiteness of this state space implies eventual periodicity. The outcome sequence, being a projection, is also eventually periodic.
The least eventual period of a sequence is the smallest positive shift preserving all sufficiently late terms; its least preperiod is the earliest index from which that shift works. A zero preperiod means pure periodicity. { The least eventual period divides every eventual period: if two positive shifts preserve a sufficiently late tail, their positive difference also preserves a sufficiently late tail. The Euclidean algorithm therefore shows that their greatest common divisor is an eventual period.}

For example, the game $S=\{3,7,20\}$ has least eventual period 23 in both sequences, but the outcome sequence begins repeating at index 21 and the Grundy sequence at index 31. We will use this game as a running example; {Section~\ref{sec:mainproof} illustrates reconstruction, and Section~\ref{sec:positive} certifies the sequence and its preperiods.}

{ Three-element subtraction sets are the focus of this paper. Throughout the main proof, unless otherwise stated, fix $S=\{x,y,z\}$ with $0<x<y<z$, and write $b(n)=g_S(n)$.} {Write $P=\{n\ge0:b(n)=0\}$ for the set of losing positions, and let $\pi=\ind_P$ denote its indicator function, defined by
\[
\pi(n)=
\begin{cases}
1,& n\in P,\\
0,& n\notin P,
\end{cases}
\qquad (n\in\Z).
\]
In particular, $\pi(n)=0$ for negative indices. This convention will allow us to express the Boolean outcome recurrence without treating illegal moves separately.} Let $q,\mu$ denote the least period and preperiod of $\pi$, and $\pp,\mug$ those of $b$. Necessarily $q\mid\pp$ and $\mu\le\mug$. Our goal is to show that $q$ itself is a Grundy period.

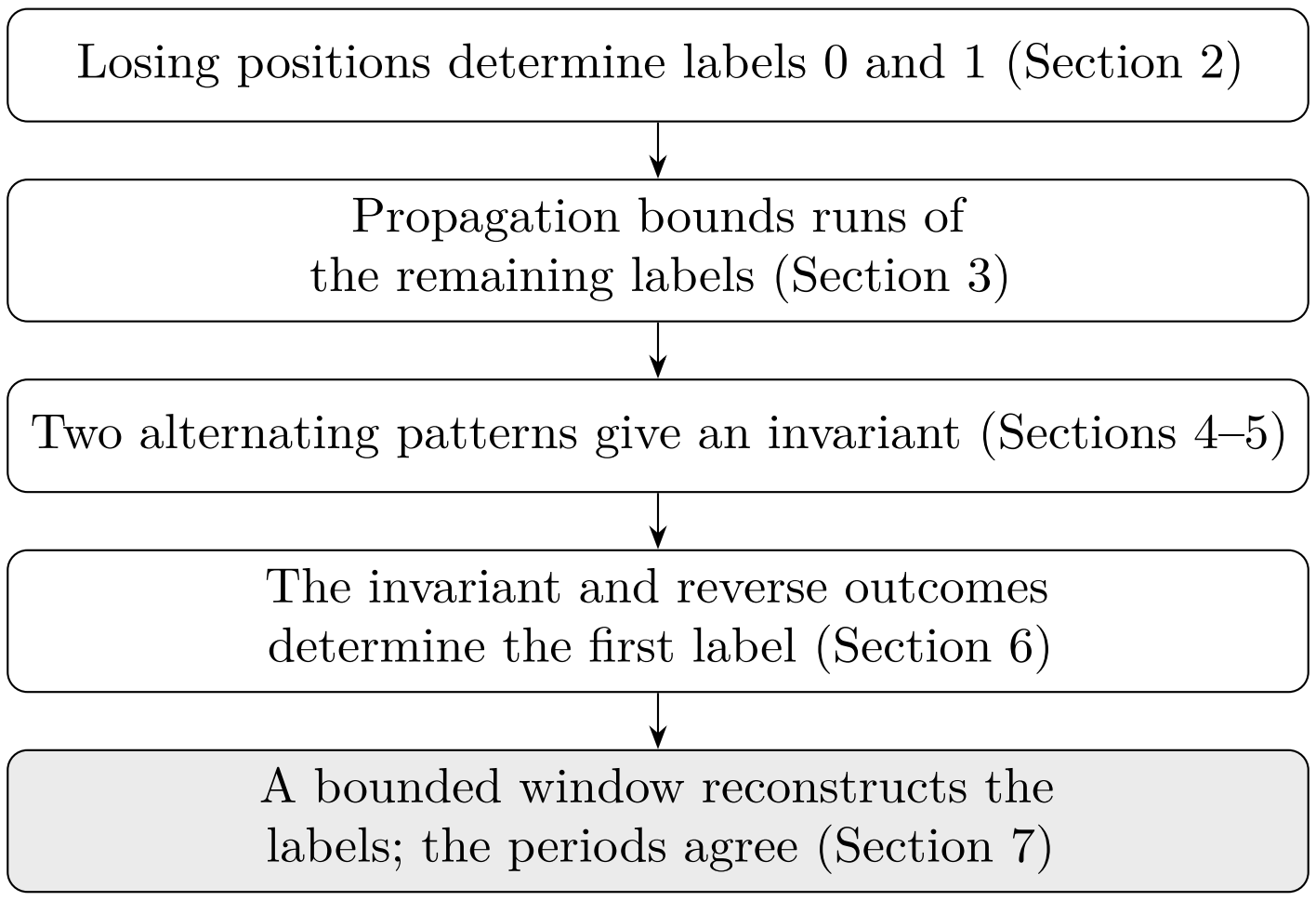
\begin{figure}[htbp]
\centering
\begin{tikzpicture}[>=Stealth, node distance=4mm, roadstep/.style={draw,rounded corners,align=center,text width=9cm,minimum height=8mm,font=\small}]
\node[roadstep] (a) {Losing positions determine labels 0 and 1 (Section~\ref{sec:high})};
\node[roadstep,below=of a] (b) {Propagation bounds runs of the remaining labels (Section~\ref{sec:propagation})};
\node[roadstep,below=of b] (c) {Two alternating patterns give an invariant (Sections~\ref{sec:color}--\ref{sec:orientation})};
\node[roadstep,below=of c] (d) {The invariant and reverse outcomes determine the first label (Section~\ref{sec:reverse})};
\node[roadstep,below=of d,fill=black!8] (e) {A bounded window reconstructs the labels; the periods agree (Section~\ref{sec:mainproof})};
\foreach \u/\v in {a/b,b/c,c/d,d/e}{\draw[->] (\u)--(\v);}
\end{tikzpicture}
\caption{The mathematical route to the main theorem.}\label{fig:roadmap}
\end{figure}

{If a bounded window of outcomes determines each sufficiently late Grundy value by the same rule, shifting that window by $q$ leaves the answer unchanged. Reconstruction from the entire history would not suffice, since the history may contain a nonperiodic prefix. Figure~\ref{fig:roadmap} outlines how we obtain a local rule: locate the start of each run of unknown values and determine its initial value.}

\Needspace{9\baselineskip}
\section{{What information do the losing positions retain?}}\label{sec:high}
A first simplification is that the labels zero and one are not independent. Knowing where the zeros occur locates all the ones by a single translation. This classical pairing property \cite{ferguson,winning} is worth proving, since we use it repeatedly.
\begin{lemma}[Ferguson's pairing property]\label{lem:pair}
{For any finite nonempty subtraction set $S$, with least move $x=\min S$,} the value $g_{{S}}(n)$ is one if and only if $n\ge x$ and $g_{{S}}(n-x)=0$.
\end{lemma}
\begin{proof}
Induct on $n$. If $n<x$, the Grundy value is zero. For $n\ge x$, suppose $g_{{S}}(n-x)=0$. The move $x$ supplies zero among the options. No legal option $n-s$ can have value one: by induction this would give $n-s-x\ge0$ and $g_{{S}}(n-s-x)=0$, a legal zero option of the zero-valued position $n-x$. Thus the mex is one. Conversely, suppose $g_{{S}}(n)=1$. The value at $n-x$ is not one. If it were at least two, it would have a legal zero option $n-x-s$. By induction $g_{{S}}(n-s)=1$, contrary to $g_{{S}}(n)=1$. Hence $g_{{S}}(n-x)=0$.
\end{proof}

For example, the game $\{3,4,7\}$ has the repeating word $0001112223$ (verified by the initial ten mex evaluations and the circular recurrence). Knowing its zeros at residues $0,1,2$ modulo ten locates the ones at residues $3,4,5$. The remaining four labels must be two or three. The same reduction holds without any assumption of pure periodicity.
\begin{definition}
A position is \emph{high} if its Grundy value is two or three. Define $H=\{n\ge0:b(n)\in\{2,3\}\}$ and its indicator $h(n)$, extended by zero for negative arguments. Pairing gives
\begin{equation}\label{eq:h}
 h(n)=1-\pi(n)-\pi(n-x),\qquad n\ge0.
\end{equation}
A high $x$-run is a maximal sequence of high positions in an arithmetic progression of difference $x$.
\end{definition}

For any sequence of positions spaced $x$ apart, a zero and its paired one are followed by an interval of unknown high values, if any, until the next zero (if there is one). The high values alternate, because two positions separated by a legal move cannot share a Grundy value. A high run could in principle be very long; we will soon rule this out. First note how the mex rule links the unknown labels.
Call $m=n-s$ a high predecessor of a high position $n$ if $s\in S$ and $m\in H$. We write $n\xrightarrow{s}m$ for this relation, and call it a high edge. A high position with no high predecessor is called a \textit{root}.
\begin{proposition}[{The high-predecessor rule}]\label{thm:high}
Every high position has at most one high predecessor. A root has value two. If $m$ is the unique high predecessor of $n$, then
\[
 b(n)=5-b(m).
\]
\end{proposition}
\begin{proof}
A high value requires both zero and one among the legal options, necessarily at distinct predecessors. There are at most three legal moves, so at most one other predecessor can be high. If none is high, the option-value set is exactly $\{0,1\}$ and the mex is two. If one is high, the option-value set is either $\{0,1,2\}$ or $\{0,1,3\}$, with mex three or two, respectively.
\end{proof}

{The high-predecessor rule reconstructs the Grundy prefix from the outcome prefix in linear time, but the backward chain of high predecessors may reach into the nonperiodic region.}

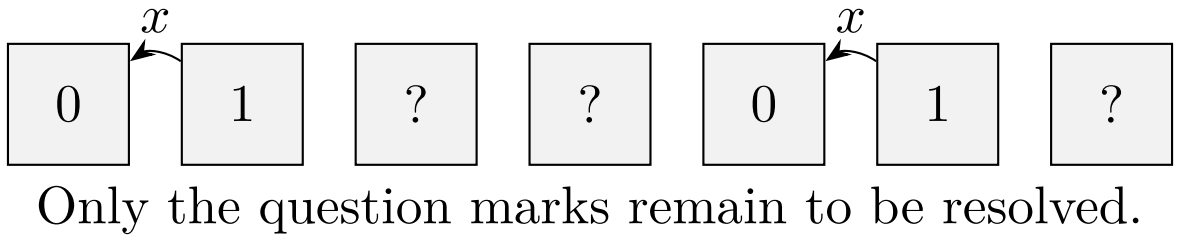
\begin{figure}[htbp]
\centering
\begin{tikzpicture}[every node/.style={font=\small},>=Stealth]
\foreach \i/\v in {0/0,1/1,2/?,3/?,4/0,5/1,6/?}{
\node[draw,minimum size=8mm,fill=black!5] (p\i) at (1.15*\i,0) {\v};}
\foreach \i/\j in {1/0,5/4}{\draw[->] (p\i) to[bend right=35] node[above]{$x$} (p\j);}
\node at (3.45,-.7) {Only the question marks remain to be resolved.};
\end{tikzpicture}
\caption{A schematic progression with spacing $x$: every zero determines its following one. The question marks denote high labels, not arbitrary unknown outcomes.}
\end{figure}
{Instead, we search backward in steps of $x$ to the start of the current high run. This resembles Manabe's backward-chain method \cite[Definition~34 and Theorem~35]{manabe}; the next section bounds the search independently of the period.}
\section{{Bounded runs of unknown labels}}\label{sec:propagation}
Could an arithmetic progression of difference $x$ eventually contain only twos and threes? The answer follows from a small observation about losing positions, using just the three moves.
The Boolean recurrence is particularly simple:
\begin{equation}\label{eq:boolean}
 \pi(n)=(1-\pi(n-x))(1-\pi(n-y))(1-\pi(n-z)),\qquad n\ge0.
\end{equation}
An illegal move contributes a factor one by our convention. The first $x$ positions are losing. A losing position has no losing option, and a winning position has at least one.
\begin{theorem}[Forward propagation of losing positions]\label{thm:forward}
For every $t\in P$, exactly one of $t+y+z-x$ and $t+y+z$ belongs to $P$. Equivalently,
\begin{equation}\label{eq:forward}
 \pi(t)=1\ \Longrightarrow\ \pi(t+y+z-x)+\pi(t+y+z)=1.
\end{equation}
\end{theorem}
\begin{proof}
Since $t$ is losing, $t+y$ and $t+z$ are winning. At $t+y+z$, the options obtained by subtracting $y$ and $z$ are therefore both winning. All three moves are legal there. The Boolean recurrence reduces to $\pi(t+y+z)=1-\pi(t+y+z-x)$, proving the assertion.
\end{proof}

\begin{figure}[htbp]
\centering
\begin{tikzpicture}[>=Stealth,node distance=15mm, every node/.style={font=\small}, b/.style={draw,rounded corners,align=center,inner sep=5pt}]
\node[b] (t) at (0,2.7) {$t\in P$};
\node[b] (u) at (-2,1.35) {$t+y\notin P$};
\node[b] (v) at (2,1.35) {$t+z\notin P$};
\node[b] (n) at (0,0) {$t+y+z$};
\node[b] (m) at (4,0) {$t+y+z-x$};
\draw[->] (u)--node[left]{$y$}(t); \draw[->] (v)--node[right]{$z$}(t);
\draw[->] (n)--node[left]{$z$}(u); \draw[->] (n)--node[right]{$y$}(v);
\draw[->] (n)--node[above]{$x$}(m);
\node[align=center] at (2,-.65) {Exactly one of these two positions is losing.};
\end{tikzpicture}
\caption{All arrows are legal subtraction moves. The two known winning options force complementary outcomes at the bottom pair.}\label{fig:forward}
\end{figure}
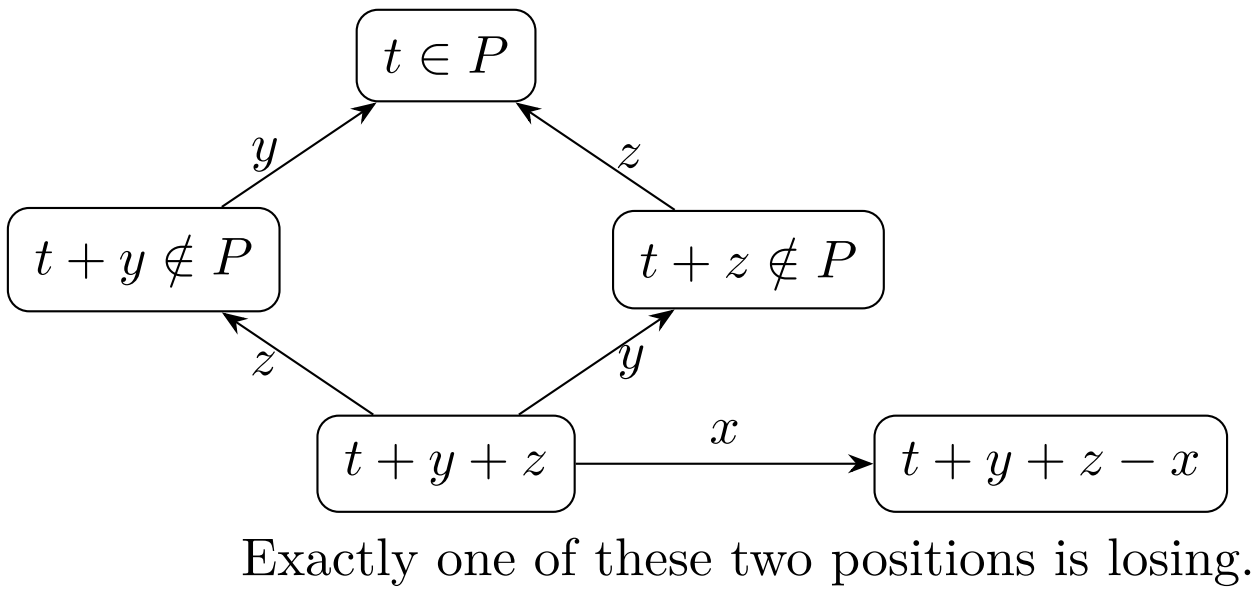

For instance, with $S=\{3,7,20\}$, a losing position $t$ forces exactly one of $t+24,t+27$ to be losing. Starting at zero, the losing member is 24; from 24 it is 48. Both increments preserve the residue modulo three. What if the increments do not preserve the residue? Repetition returns to the original class.

Put $L_0=y+z$, $e=\gcd(x,L_0)$ and
\begin{equation}\label{eq:M}
 M=\frac{y+z}{\gcd(x,y+z)}.
\end{equation}
The number of iterations needed to return to the original residue modulo $x$ is $x/e$. Notice that $M\ge3$ since $y+z>2x$.
\begin{theorem}[Residue completeness and uniform gaps]\label{thm:gaps}
Every residue class modulo $x$ contains infinitely many losing positions. For each $t\in P$ there is $t'\in P$ with
\begin{equation}\label{eq:gap}
 t<t'\le t+\lcm(x,y+z)=t+xM,\qquad t'\equiv t\pmod x.
\end{equation}
The completeness assertion holds modulo every positive divisor of $x$ as well.
\end{theorem}
\begin{proof}
By Theorem~\ref{thm:forward}, define $F(t)$ to be the unique losing member of $\{t+y+z-x,t+L_0\}$. Then $F(t)>t$ and $F(t)\equiv t+L_0\pmod x$. Put $m=x/e$. Iterating $m$ times returns to the original residue modulo $x$, and every increment is at most $L_0$. Thus $t'=F^m(t)$ satisfies \eqref{eq:gap}. Since every class modulo $x$ contains an initial losing position $u\in[0,x-1]$, the sequence $F^{jm}(u)$, $j\ge0$, is strictly increasing within that class and consists entirely of losing positions. Reduction modulo a divisor proves the last assertion.
\end{proof}

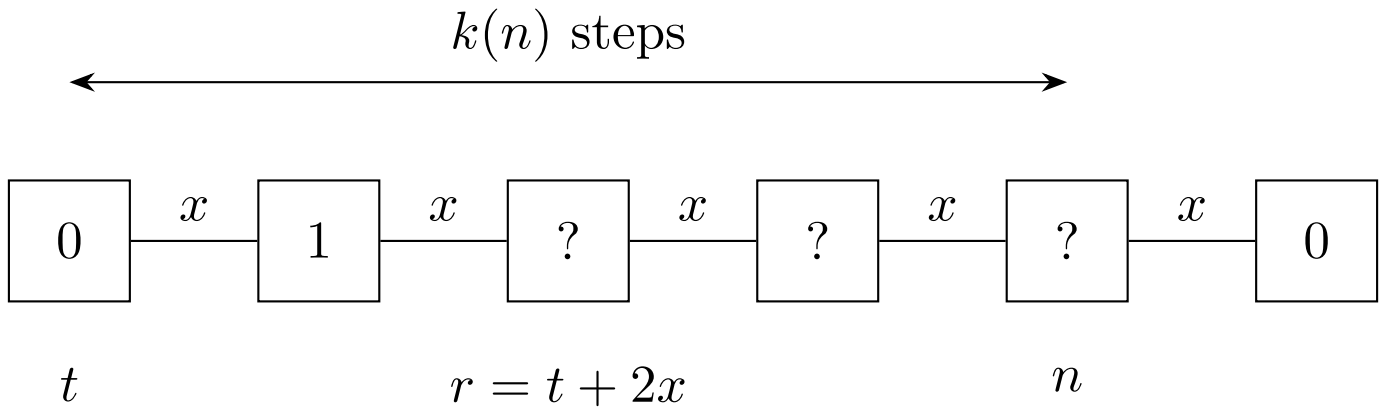
\begin{figure}[htbp]
\centering
{
\begin{tikzpicture}[>=Stealth,every node/.style={font=\small,text=black},every path/.style={draw=black}]
\foreach \i/\v in {0/0,1/1,2/?,3/?,4/?,5/0}{
\node[draw=black,minimum size=8mm] (a\i) at (1.65*\i,0) {$\v$};}
\foreach \i/\j in {0/1,1/2,2/3,3/4,4/5}{\draw (a\i)--node[above]{$x$}(a\j);}
\node[below=3mm of a0] {$t$}; \node[below=3mm of a2] {$r=t+2x$};
\node[below=3mm of a4] {$n$};
\draw[<->] (0,1.05)--node[above]{$k(n)$ steps} (6.6,1.05);
\end{tikzpicture}}
\caption{{A schematic high run with $k(n)=4$. The question marks are high labels; the outcomes locate $t$ and hence $r$.}}\label{fig:runsearch}
\end{figure}

Given a high position $n$, look backward in steps of $x$ until reaching the first losing position $t$. Pairing gives value one at $t+x$, so the current high run begins at $r=t+2x$. Write $k(n)$ for the number of backward steps from $n$ to $t$, as illustrated in Figure~\ref{fig:runsearch}.
\begin{corollary}[Bounded high runs]\label{cor:runs}
Each high $x$-run has at most $M-2$ positions. For every $n\in H$, let
\begin{equation}\label{eq:k}
 k(n)=\min\{j\ge0:\pi(n-jx)=1\}.
\end{equation}
Then $2\le k(n)\le M-1$, and the first position of its high $x$-run is
\begin{equation}\label{eq:r}
 r(n)=n-(k(n)-2)x.
\end{equation}
\end{corollary}
\begin{proof}
Within any residue class modulo $x$, there is an initial losing position and infinitely many subsequent losing positions. Consecutive losing positions $t,t+Kx$ in that class have $2\le K\le M$: the lower bound follows from the legal move $x$, the upper bound from Theorem~\ref{thm:gaps}. The position $t+x$ has value one by pairing. All $K-2$ intermediate positions $t+2x,\ldots,t+(K-1)x$ are neither zero nor one, since their immediate $x$-predecessors are not losing. These are precisely the high runs, allowing an empty run if $K=2$. The formulas follow.
\end{proof}

The high run is now bounded. A run beginning at $r$ has one of the two patterns $2,3,2,3,\ldots$ or $3,2,3,2,\ldots$. The outcomes locate $r$ but do not yet distinguish these patterns. At $r$ the $x$-option has value one, so only the longer moves can supply a high predecessor. We now seek a way to orient those longer edges without knowing their labels.
\section{{An alternating pattern hidden in the outcomes}}\label{sec:color}
{To orient a high run, we first examine the interaction between its $x$-edges and the longer edges. A high edge of length $y$ or $z$ forces a subsequent edge of length $x$.}
\begin{lemma}[Forced two-step propagation]\label{thm:forcedsteps}
If $n\xrightarrow{s}m=n-s$ is a {high edge} with $s\in\{y,z\}$, then $m\xrightarrow{x}m-x$ is also a {high edge}. In particular,
\[
 b(n)=b(n-s-x).
\]
\end{lemma}
\begin{proof}
Since $n$ is high with a high predecessor reached by $s$, its other two options have values zero and one. Its $x$-predecessor cannot have value zero by pairing, and hence has value one. The high vertex $m$ satisfies $m\ge x$, and pairing implies $b(m-x)\ne0$. The move $s$ is legal from $n-x$ to $m-x$; since $b(n-x)=1$, its option cannot have value one. Thus $b(m-x)\in\{2,3\}$, giving the required {edge}. Applying the alternation twice proves the equality of the endpoint values.
\end{proof}
Can we imitate the alternation of the unknown labels using only known outcomes? At a high $x$-edge the two longer options have values zero and one, so the outcome of the middle option is a natural candidate for a binary marker. The forced step above makes the same marker work across the longer edges as well. We choose the bit to be zero when the middle move reaches a losing position, and one otherwise.
\begin{lemma}[Canonical Boolean coloring]\label{thm:color}
For $n\in H$ set
\begin{equation}\label{eq:color}
c(n)=1-\pi(n-y).
\end{equation}
Then every {high edge} $n\to m$ satisfies $c(n)+c(m)=1$.
\end{lemma}
\begin{proof}
Consider the three possible labels.

\emph{Label $x$.} The two other options of $n$ are zero and one. In particular, $b(n-y)\in\{0,1\}$. By pairing,
\[
 \pi(n-y)+\pi(n-y-x)=1.
\]
Since $m=n-x$, this gives $c(n)+c(m)=1$. The convention for negative arguments of $\pi$ covers the case $n-y-x<0$.

\emph{Label $y$.} Since $m=n-y$ is high, $c(n)=1$. The remaining options satisfy $b(n-x)=1$ and $b(n-z)=0$ (the $x$-option is not zero by pairing). Lemma~\ref{thm:forcedsteps} gives a high $x$-option of $m$, so its $y$- and $z$-options are both legal and their values are zero and one. The commuting square in Figure~\ref{fig:colorsquare} shows that $m-z=(n-z)-y$ is a legal option of the zero-valued position $n-z$, so it cannot have value zero. Hence $b(m-z)=1$ and $b(m-y)=0$, which implies $c(m)=0$.

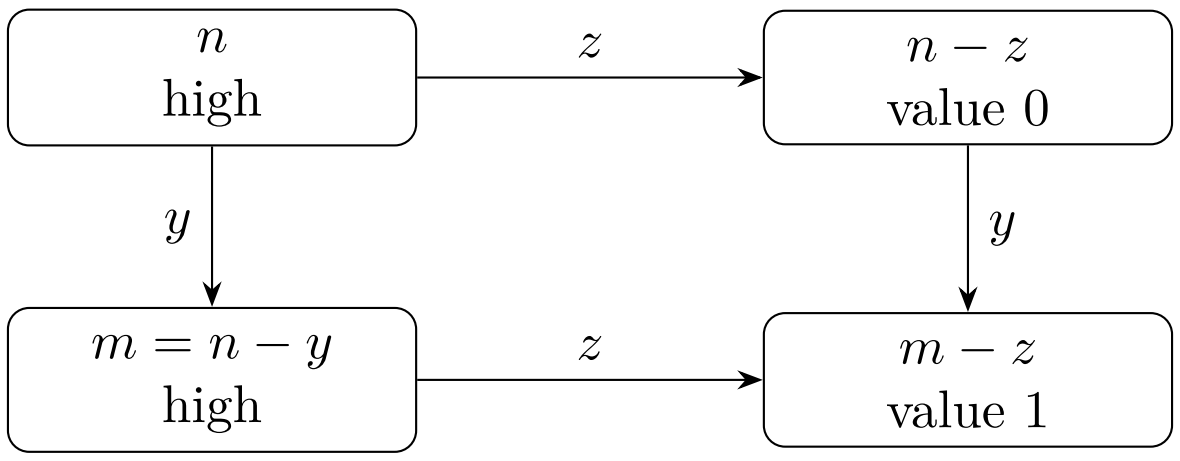
\begin{figure}[htbp]
\centering
{
\begin{tikzpicture}[>=Stealth,every node/.style={font=\small,text=black},every path/.style={draw=black},v/.style={draw=black,rounded corners,align=center,minimum width=27mm}]
\node[v] (a) at (0,2) {$n$\\high};
\node[v] (b) at (5,2) {$n-z$\\value $0$};
\node[v] (c) at (0,0) {$m=n-y$\\high};
\node[v] (d) at (5,0) {$m-z$\\value $1$};
\draw[->] (a)--node[above]{$z$}(b);\draw[->] (a)--node[left]{$y$}(c);
\draw[->] (b)--node[right]{$y$}(d);\draw[->] (c)--node[above]{$z$}(d);
\end{tikzpicture}}
\caption{{For a high $y$-edge, forced two-step propagation makes the $y$- and $z$-options of $m$ low. The shared corner cannot be zero, so it is one.}}\label{fig:colorsquare}
\end{figure}

\emph{Label $z$.} Now $b(n-x)=1$ and $b(n-y)=0$, so $c(n)=0$. Lemma~\ref{thm:forcedsteps} again supplies a high $x$-option of $m=n-z$. Its remaining two options have values zero and one. Since $m-y=(n-y)-z$ is a legal option of a zero-valued position, it has value one, giving $c(m)=1$.
\end{proof}
The legality of the options in the last two cases is not an extra assumption: a high vertex with a high predecessor must have two further legal options of values zero and one.

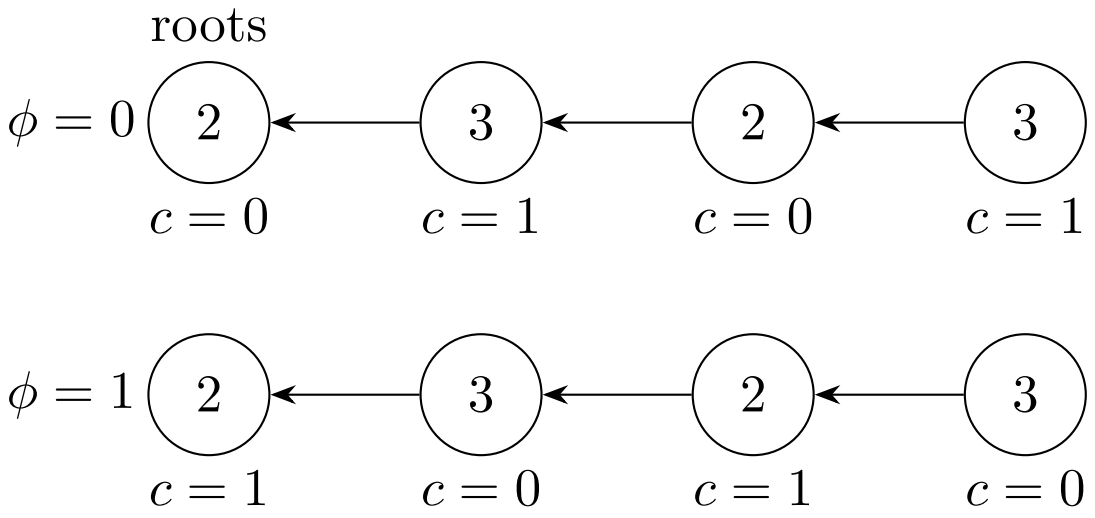
\begin{figure}[htbp]
\centering
\begin{tikzpicture}[>=Stealth,every node/.style={font=\small}]
\foreach \row/\phase in {0/0,1/1}{
\node[anchor=east] at (-.35,-1.8*\row) {$\phi=\phase$};
\foreach \i in {0,1,2,3}{
\pgfmathtruncatemacro{\val}{2+mod(\i,2)}
\pgfmathtruncatemacro{\colorbit}{mod(\i+\phase,2)}
\node[circle,draw,minimum size=8mm] (n\row\i) at (1.8*\i,-1.8*\row) {$\val$};
\node at (1.8*\i,-1.8*\row-.62) {$c=\colorbit$};}
\foreach \i/\j in {1/0,2/1,3/2}{\draw[->] (n\row\i)--(n\row\j);}}
\node at (0,.65) {roots};
\end{tikzpicture}
\caption{The two possible component phases. In each row both the high value and the canonical color alternate; their relative phase is constant.}\label{fig:phase}
\end{figure}

Along a high edge, both $b(n)-2$ and $c(n)$ switch between zero and one. They therefore either agree at both ends or disagree at both ends. Figure~\ref{fig:phase} illustrates the two possibilities. We call their discrepancy the phase; it is the one bit of information that the coloring alone does not supply.
\begin{proposition}[{Phase conservation}]\label{thm:rootphase}
For $n\in H$, define
\[
 \phi(n)=(b(n)-2)\xor c(n),
\]
where $\xor$ denotes addition modulo two. The phase is constant along every high edge.
\end{proposition}
\begin{proof}
By Proposition~\ref{thm:high}, $b(n)-2$ changes bit along each edge, and by Lemma~\ref{thm:color}, so does $c(n)$. Their exclusive OR is therefore invariant.
\end{proof}

{The color $c(n)$ is known from the outcomes; the phase $\phi(n)$ is the only missing bit. On a phase-zero edge, the color therefore determines the orientation of the high values. We first show that every high $z$-edge has phase zero.}
\section{The largest-move invariant and ordinary initialization}\label{sec:orientation}
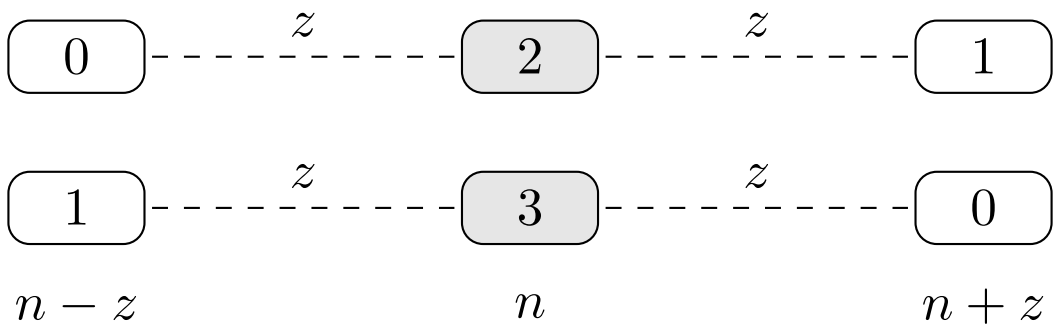
\begin{figure}[htbp]
\centering
\begin{tikzpicture}[every node/.style={font=\small}]
\foreach \a/\b/\c/\j in {0/2/1/0,1/3/0/1}{
\node[draw,rounded corners,minimum width=9mm] at (0,-\j) {$\a$};
\node[draw,fill=black!10,rounded corners,minimum width=9mm] at (3,-\j) {$\b$};
\node[draw,rounded corners,minimum width=9mm] at (6,-\j) {$\c$};
\draw[dashed] (.5,-\j)--node[above]{$z$}(2.5,-\j);\draw[dashed] (3.5,-\j)--node[above]{$z$}(5.5,-\j);}
\node at (0,-1.65) {$n-z$};\node at (3,-1.65) {$n$};\node at (6,-1.65) {$n+z$};
\end{tikzpicture}
\caption{The phase-one invariant: both neighboring labels at distance $z$ are low.}\label{fig:invariant}
\end{figure}

{Before the move $z$ becomes available, the game is the two-move game $\{x,y\}$, in which every high position has phase zero. This initial condition leads to the invariant in Figure~\ref{fig:invariant}: a phase-one high position has low values at distance $z$ on both sides. The backward identity excludes phase one on high $z$-edges; the forward identity both supports the induction and supplies the successor information needed for high $y$-edges.}
\Needspace{9\baselineskip}
\begin{theorem}[Largest-move phase invariant]\label{thm:invariant}
If $n\in H$ and $\phi(n)=1$, then $n\ge z$ and
\begin{equation}\label{eq:invariant}
 b(n-z)=b(n)-2,\qquad b(n+z)=3-b(n).
\end{equation}
\end{theorem}
\begin{proof}
Before $z$, the game agrees with the two-move game $\{x,y\}$. Any high position there has value two and, by pairing, its $x$-option is one and its $y$-option zero. Hence its phase is zero. In particular every phase-one position lies at or beyond $z$.

{We prove both identities by strong induction on the phase-one index $n$. Since the sequence is already defined by \eqref{eq:mex}, the induction hypothesis includes both identities for every smaller phase-one index $m$, including the value at $m+z$ even when $m+z>n$.}

{ \emph{Case 1. $b(n)=2$.}} Since $\phi(n)=1$, we have $c(n)=1$. Neither the $y$-option nor the $x$-option is zero, the latter by pairing. The mex two requires a zero option, so $b(n-z)=0$.

\smallskip\noindent{ \emph{Case 1a. A high $x$-option.}} If $n-x$ is high, its value is three and it has phase one by phase conservation. The induction hypothesis gives $b(n-x+z)=0$; pairing yields $b(n+z)=1$.

\smallskip\noindent{ \emph{Case 1b. A low $x$-option.}} Otherwise $b(n-x)=1$ and $b(n-2x)=0$. { Our target is $b(n+z)=1$. By pairing it suffices to show that $n+z-x$ is losing. Consider its three options, which are all legal.} Its $z$-option has value one. Its $x$-option $n+z-2x$ is winning because it has a $z$-move to the losing position $n-2x$. Since $b(n-y)$ is neither zero nor two, it is one or three. If it is one, pairing gives $b(n-y-x)=0$, and therefore the $y$-option $n+z-x-y$ is winning. If it is three, Lemma~\ref{thm:forcedsteps} and Proposition~\ref{thm:rootphase} show that $n-y-x$ is a phase-one high vertex of value two. Applying induction there gives $b(n-y-x+z)=1$, so the $y$-option is again winning. Thus all options of $n+z-x$ are nonzero, and $b(n+z-x)=0$. Pairing gives $b(n+z)=1$.

{ \emph{Case 2. $b(n)=3$.}} Phase one implies $c(n)=0$, so $b(n-y)=0$. The remaining two options have values one and two. If $b(n-z)=2$, phase conservation gives phase one at $n-z$; induction would yield $b((n-z)+z)=1$, contradicting $b(n)=3$. Therefore $b(n-z)=1$ and $b(n-x)=2$. Phase conservation and induction at $n-x$ imply $b(n+z-x)=1$. Moreover $b(n+z-y)\ne0$, because it has a legal $z$-move to the losing position $n-y$. The $z$-option of $n+z$ is $n$, of value three. Thus all options of $n+z$ are nonzero and $b(n+z)=0$.

The earlier zeros used above are legal positions by pairing, and Lemma~\ref{thm:forcedsteps} ensures the legality of the forced $x$-step. All induction indices are smaller than $n$.
\end{proof}

\begin{corollary}[Orientation of high $z$-edges]\label{cor:zedge}
Whenever $n,n-z\in H$, the edge has phase zero and
\[
 b(n)=2,\qquad b(n-z)=3.
\]
\end{corollary}
\begin{proof}
Theorem~\ref{thm:invariant} excludes phase one because the $z$-predecessor is high. The other two options of $n$ have values zero and one; pairing forces $b(n-x)=1$, $b(n-y)=0$. Thus $c(n)=0$, which together with phase zero implies $b(n)=2$. Alternation gives the value three at $n-z$.
\end{proof}

In the running example $\{3,7,20\}$, the position $22$ has value two, and its $y$-option at 15 has value one, giving phase one. The values at $2$ and $42$ are zero and one, respectively, just as the invariant predicts. These values can be checked by the mex rule or the word in Section~\ref{sec:positive}.

\section{{Reading the outcomes backwards}}\label{sec:reverse}
{To orient the remaining high $y$-edges, we use a symmetry of the periodic outcome sequence: every winning residue has a losing successor as well as a losing predecessor. Together with pairing, this will force a successor of value one, which the phase-one invariant rules out for the relevant high position. This symmetry is not assumed during the transient.}
\begin{figure}[htbp]
\centering
\begin{tikzpicture}[
  >=Stealth,
  item/.style={draw,rounded corners,minimum width=26mm,minimum height=9mm,font=\small},
  movelabel/.style={font=\footnotesize,above=4pt,inner sep=1pt}
]
\node[item] (l) at (0,0) {Losing};
\node[item,fill=black!8] (w) at (4.5,0) {Winning};
\node[item] (r) at (9,0) {Losing};
\draw[->] (w.west) -- node[movelabel] {a legal move} (l.east);
\draw[->] (r.west) -- node[movelabel] {a legal move} (w.east);
\end{tikzpicture}
\caption{In the periodic tail, a winning residue has both a losing predecessor and a losing successor, possibly using different moves.}
\end{figure}
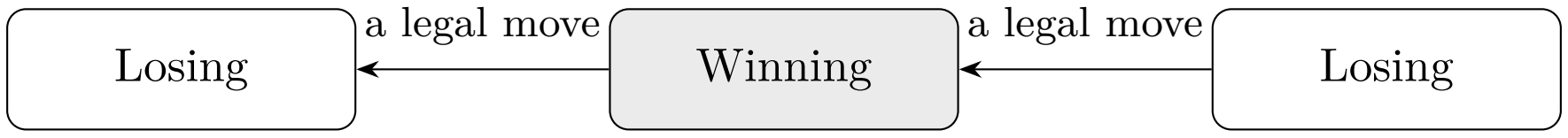
{The following cyclic reverse recurrence is Manabe's inclusion--exclusion argument \cite[Lemma~48]{manabe}, applied here to the eventual outcome period rather than to a purely periodic sequence. It concerns only outcomes, not the reverse mex of the full labels (for a related reverse-mex result in a specific three-move family, see \cite{pass}).}

Let $A\subseteq\Z_q$ consist of the eventual losing residues, so that $\pi(n)=\ind_A(n\bmod q)$ for $n\ge\mu$. All residue computations are taken modulo $q$.
\begin{lemma}[Reverse outcome recurrence]\label{lem:reverse}
For the three-element set $S=\{x,y,z\}$, the forward outcome recurrence on $\Z_q$ implies the reverse one:
\begin{equation}\label{eq:reverse}
 \ind_A(r)=\prod_{s\in S}(1-\ind_A(r+s)).
\end{equation}
Equivalently, every winning residue has a losing successor, and no losing residue has a losing successor.
\end{lemma}
\begin{proof}
The forward recurrence gives $\bigcup_{s\in S}(A+s)=\Z_q\setminus A$ and also implies that no pair of elements of $A$ differs by a move. Hence $\bigcup_{s\in S}(A-s)\subseteq\Z_q\setminus A$.
The one-set terms in the two inclusion--exclusion formulas agree; so do the pairwise intersection sizes, since $|A\cap(A+d)|=|A\cap(A-d)|$. For the triple intersection, suppose $r-s\in A$ for all $s\in S$. For any $t\in S$ and any $s\in S$, the residue $r+t-s$ differs from the losing residue $r-s$ by the legal move $t$, so it is not in $A$. Applying the forward outcome recurrence at $r+t$ shows $r+t\in A$. Thus
\[
 \bigcap_{s\in S}(A+s)\subseteq\bigcap_{s\in S}(A-s).
\]
Inclusion--exclusion with three sets gives
\[
 |\Z_q\setminus A|=\left|\bigcup_{s\in S}(A+s)\right|
 \le\left|\bigcup_{s\in S}(A-s)\right|
 \le|\Z_q\setminus A|.
\]
Equality gives the reverse recurrence. All uses of the forward recurrence on residues are justified by taking sufficiently large lifts, where every predecessor is in the periodic region.
\end{proof}

This counting argument explains a second role of the three-move hypothesis. For three translates, the singleton and pairwise contributions cancel in the comparison of the two union sizes, leaving the triple intersection with a positive sign. With four translates an additional, negative term appears, so this comparison alone no longer proves the reverse recurrence.

\begin{corollary}[Successor values in the periodic region]\label{cor:successor}
If $m\in H$ and $m\ge\mu+x$, at least one of $m+x,m+y,m+z$ has Grundy value zero and at least one has value one. The two corresponding move labels are distinct.
\end{corollary}
\begin{proof}
Both $\pi(m)$ and $\pi(m-x)$ are zero, and their arguments lie in the periodic outcome region. Applying Lemma~\ref{lem:reverse} at $m$ supplies a losing successor; applying it at $m-x$ supplies a losing position $m-x+s$ for some $s\in S$. Pairing implies $b(m+s)=1$. The two values are different, so the labels are distinct.
\end{proof}

\Needspace{9\baselineskip}
\begin{theorem}[Eventual orientation of high $y$-edges]\label{thm:yedge}
If $n,n-y\in H$ and $n\ge\mu+x+y$, then the edge has phase zero and
\[
 b(n)=3,\qquad b(n-y)=2.
\]
\end{theorem}
\begin{proof}
Put $m=n-y$. Suppose that the edge has phase one. Since $m$ is high, $c(n)=1$, so $b(n)=2$ and $b(m)=3$. Theorem~\ref{thm:invariant} gives $b(m+z)=0$; also $b(m+y)=2$. Pairing excludes $b(m+x)=1$, since $m$ is high. Thus none of the three successors has value one. But $m\ge\mu+x$, contradicting Corollary~\ref{cor:successor}. Consequently the edge has phase zero. Since $c(n)=1$, it follows that $b(n)=3$ and $b(m)=2$.
\end{proof}
\begin{remark}
Unlike the $z$-orientation result, the $y$-orientation result requires a sufficiently late position. This suffices for local reconstruction in the periodic tail.
\end{remark}

We can now read the first high label of a sufficiently late run directly from the outcomes. { Proposition~\ref{thm:high}, Corollary~\ref{cor:zedge}, and Theorem~\ref{thm:yedge} give the following exhaustive cases for a run beginning at $r$ when $r\ge\mu+x+y$, since its $x$-option has value one:}
\begin{center}
\begin{tabular}{lc}\toprule
High option at the beginning of the run & Initial label\\\midrule
None & 2\\
Middle move $y$ & 3\\
Largest move $z$ & 2\\\bottomrule
\end{tabular}
\end{center}
Consequently, if $r$ begins a high $x$-run and $r\ge\mu+x+y$, then
\begin{equation}\label{eq:runstart} b(r)=2+h(r-y). \end{equation}
This is the missing local rule. Its right-hand side uses only outcomes by pairing. Together with the bounded search of Section~\ref{sec:propagation}, it makes reconstruction local.
\section{{Local reconstruction and period equality}}\label{sec:mainproof}
To reconstruct a late Grundy label, first test for a zero at $n$ or $n-x$. If neither test succeeds, find the most recent zero in the $x$-progression, determine the first high label by \eqref{eq:runstart}, and alternate up to $n$. The next theorem gives a sufficient outcome window for this procedure.
\Needspace{9\baselineskip}
\begin{theorem}[Finite-window reconstruction]\label{thm:local}
Put $N_0=\mu+y+(M-2)x$. For every $n\ge N_0$,
\begin{equation}\label{eq:local}
 b(n)=\begin{cases}
 0,&\pi(n)=1,\\
 1,&\pi(n-x)=1,\\
 2+\bigl((k(n)\bmod2)\xor h(r(n)-y)\bigr),&n\in H,
 \end{cases}
\end{equation}
where $k(n)$ and $r(n)$ are defined in \eqref{eq:k} and \eqref{eq:r}.
In particular the right-hand side is determined by the Boolean values on the interval $[n-y-(M-2)x,n]$, which lies in the periodic outcome region.
\end{theorem}
\begin{proof}
The first two cases follow from the definition and pairing. Suppose $n\in H$. By Corollary~\ref{cor:runs}, $2\le k(n)\le M-1$, so
\[
 r(n)\ge n-(M-3)x\ge\mu+y+x.
\]
{ Write $r=r(n)$. The local rule \eqref{eq:runstart} applies at $r$, giving $b(r)=2+h(r-y)$.} From $r$ to $n$ there are $k(n)-2$ successive high $x$-edges; each interchanges two and three. Their number has the same parity as $k(n)$, proving \eqref{eq:local}.

The search for $k(n)$ uses at most $M-1$ backward $x$-steps, so its earliest possible Boolean argument is $n-(M-1)x$. This lies in the stated interval because $y>x$. The indicator $h(r-y)$ uses $\pi(r-y)$ and $\pi(r-y-x)$, and $r-y-x\ge n-y-(M-2)x$. The other tests use $\pi(n),\pi(n-x)$. All these indices are at least $\mu$, by the hypothesis $n\ge N_0$. Hence the stated interval suffices.
\end{proof}

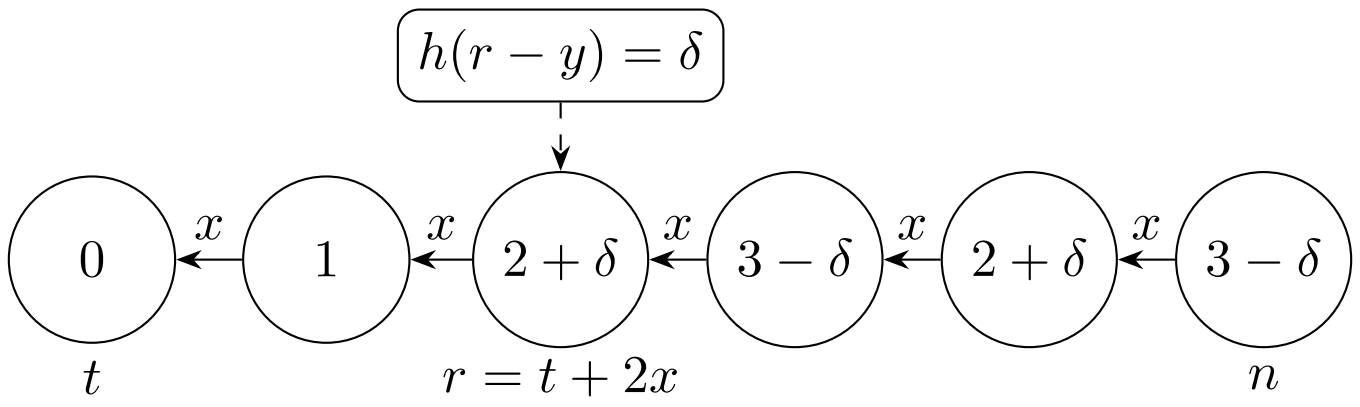
\begin{figure}[htbp]
\centering
\begin{tikzpicture}[>=Stealth,every node/.style={font=\small}]
\foreach \i/\v in {0/0,1/1,2/2+\delta,3/3-\delta,4/2+\delta,5/3-\delta}{
 \node[draw,circle,minimum size=11mm] (v\i) at (1.55*\i,0) {$\v$};
}
\foreach \i/\j in {1/0,2/1,3/2,4/3,5/4}{\draw[->] (v\i)--node[above]{$x$}(v\j);}
\node at (0,-.78) {$t$};\node at (3.1,-.78) {$r=t+2x$};\node at (7.75,-.78) {$n$};
\node[draw,rounded corners] (o) at (3.1,1.35) {$h(r-y)=\delta$};
\draw[dashed,->] (o)--(v2);
\end{tikzpicture}
\caption{Reconstruction in an $x$-run: after a zero and its paired one, the first high value is $2+\delta$, determined by one Boolean high indicator. All later high values in the run alternate.}\label{fig:local}
\end{figure}

\paragraph{Reconstruction in the running example.} For $S=\{3,7,20\}$, we have $M=9$, $\mu=21$ (certified in Section~\ref{sec:positive}), and $N_0=49$. Take $n=67$. The outcomes satisfy
\[
 \pi(67)=\pi(64)=\pi(61)=0,\qquad \pi(58)=1.
\]
Thus $67$ is high, $k(67)=3$, and $r(67)=64$. The first high label is determined by the middle option of $64$: since $\pi(57)=1$ and $\pi(54)=0$, we have $h(57)=0$ by \eqref{eq:h}. Hence $b(64)=2$. One further high $x$-step gives $b(67)=3$. All Boolean inputs lie in the sufficient window $[39,67]$; no positive Grundy label was needed as input.

\begin{proof}[Proof of Theorem~\ref{thm:main}]
For three moves, replacing $n$ by $n+q$ preserves every Boolean input in Theorem~\ref{thm:local} once $n\ge N_0$. If $n$ is high, so is $n+q$; the backward distance $k(n)$ is unchanged and $r(n+q)=r(n)+q$. Hence $b(n+q)=b(n)$, so $q$ is an eventual Grundy period. The reverse divisibility follows by projection, and the least periods agree.

For one or two moves, pairing (Lemma~\ref{lem:pair}) already reconstructs the labels from the two tests for a zero at $n$ or $n-x$, where $x$ is the least move: {if neither test succeeds, the value must be two (a case possible only for two moves).} Thus any eventual outcome period is an eventual Grundy period. The four-move example in Figure~\ref{fig:fourintro}, verified in Appendix~\ref{app:counter}, proves sharpness.
\end{proof}
\section{{Equal periods, unequal preperiods}}
The two sequences now have the same repeating rhythm. How long must we wait before the richer one settles into that rhythm? The proof gives a quantitative answer without any estimate for the period itself.
\begin{corollary}[Excess preperiod]\label{cor:preperiod}
For $S=\{x,y,z\}$ with $0<x<y<z$, let $M$ be as in \eqref{eq:M}.
\begin{equation}\label{eq:mainbound}
0\le\mug-\mu\le y+(M-2)x.
\end{equation}
\end{corollary}
\begin{proof}
The local formula gives $b(n+q)=b(n)$ for every $n\ge N_0$. Thus $\mug\le N_0$, and $\mu\le\mug$ follows by projection.
\end{proof}
{The bound depends only on the moves, not on the period. Since $M\le y+z$, it gives in particular $\mug-\mu<x(y+z)+y$.}

\subsection{An example with a genuine transient}\label{sec:positive}
Return to $S=\{3,7,20\}$. Its complete Grundy sequence is
\[
\underbrace{0001110221\,0001110221\,33220031103}_{31\text{ symbols}}
\big(\underbrace{21000111022103210021102}_{23\text{ symbols}}\big)^\infty.
\]
{ To certify this word, iterate \eqref{eq:mex} through index 73 inclusive. The length-20 states at indices $31$ through $50$ and $54$ through $73$ agree, so determinism extends the displayed period indefinitely. The period word has length 23, which is prime, and its outcome projection is nonconstant; hence both least periods are 23. Comparing $b(n)$ and $b(n+23)$ for $0\le n\le30$ gives the last Grundy disagreement at $n=30$ and the last outcome disagreement at $n=20$. Therefore $\mu=21$ and $\mug=31$.} Here $M=9$ and the excess-preperiod bound is 28, compared with the actual difference of ten.
\begin{figure}[htbp]
\centering
\begin{tikzpicture}[x=.16cm,y=1cm,every node/.style={font=\small}]
\node[anchor=east] at (-1,1.1) {Outcomes};\node[anchor=east] at (-1,0) {Grundy};
\foreach \m/\j in {21/1.1,31/0}{
\fill[black!15] (0,\j-.22) rectangle (\m,\j+.22);
\fill[black!15] (\m,\j-.22) rectangle (\m+23,\j+.22);
\draw (0,\j-.22) rectangle (\m+23,\j+.22);\draw (\m,\j-.22)--(\m,\j+.22);
\node at (\m/2,\j) {\m};\node at (\m+11.5,\j) {23};\node[anchor=west] at (\m+23,\j) {$\cdots$};}
\end{tikzpicture}
\caption{The two sequences begin repeating at different indices, but have the same eventual period.}\label{fig:transient}
\end{figure}
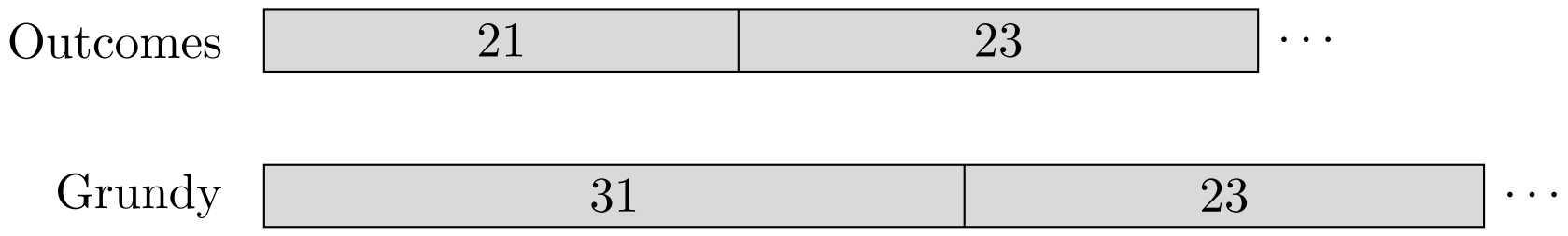

\section{{Why three moves are special: concluding remarks}}
{The equality of periods is ultimately a local recoverability result: the outcome sequence determines the high Grundy values in the tail through a window whose size depends only on the moves. The three-move restriction is crucial both for the uniqueness of a high predecessor and for the reverse outcome argument. With four moves these mechanisms need not survive, and Appendix~\ref{app:counter} shows that even with three moves the circular mex recurrence alone cannot replace ordinary initialization.}

{Theorem~\ref{thm:main} thus reduces the numerical period problem to the Boolean recurrence. Its length-$z$ states give the elementary bound $\pp=q\le 2^z$ \cite{miklospost}, in place of the four-valued state-count bound $4^z$. Iteration until a state repeats, followed by finding the least circular period of the resulting word, determines $q$ and hence $\pp$. This is a state-count bound, not a polynomial-time complexity claim in the bit length of the moves. In particular, exact least outcome periods for ordinary three-move games in \cite{miklospost} are also their least Grundy periods.}

The structural conclusion is stronger than equality of periods: Theorem~\ref{thm:local} recovers each sufficiently late Grundy label from a fixed-length outcome window, uniformly over positions. In particular, the reconstruction does not require knowing the period or retaining any positive Grundy labels. Sharper bounds on losing gaps and excess preperiods, and the possible persistence of high $y$-edges, remain natural questions. Appendix~\ref{sec:residuegraph} develops the complementary graph interpretation of this rigidity.

\section*{{Tool and computational resource statement}}

The author supports the Leiden Declaration on Artificial Intelligence and Mathematics. GPT-6.2 was used for exploratory investigations, verification of proofs, and the creation of the {figures}.

{The proofs are independent of computation. The finite checks used to certify the examples are specified in Section~\ref{sec:positive} and Appendix~\ref{app:counter}.}

\appendix
\section{Two counterexamples that explain the hypotheses}\label{app:counter}
\begin{example}[Sharpness: a four-move counterexample]\label{ex:four}
{For this example, take the four-element subtraction set $S=\{4,6,11,14\}$.} {For the ordinary game with this subtraction set, reported by Larsson and Saha~\cite[p.~33]{larssonsaha}, the Grundy sequence is}
\[
 \underbrace{000011112202331324}_{18\text{ symbols}}
 \big(\underbrace{0002111320023113200031112300321123}_{34\text{ symbols}}\big)^\infty.
\]
This identity is checkable using only finite recurrence evaluations: compute $g_{{S}}(n)$ for $0\le n<66$ by \eqref{eq:mex}. The values through index 51 give the displayed prefix and period word, and the next 14 symbols equal those at indices 18 through 31. Thus the complete states of length 14 at indices 18 through 31 and 52 through 65 coincide; determinism certifies periodicity from index 18. The Boolean projection of the 34-symbol word is two copies of $11100000011000000$ (with one denoting a losing position). This word has least circular period 17, since 17 is prime and the word is nonconstant. { The least Grundy period is a multiple of 17 by projection and a divisor of 34 by the certified period. The Grundy word is not invariant under shift 17, so its least period is 34.} In particular, the universal equality cannot extend to four moves. The other four-move example $\{5,7,14,17\}$ has respective periods 21 and 42.
\end{example}

\begin{example}[Why ordinary initial conditions matter]\label{ex:cyclic}
For $S=\{3,4,7\}$ the bi-infinite word $(0201312203012133)^\infty$ satisfies the circular mex recurrence. Indeed, for each of the following two rows of indices, the option triple (in move order $3,4,7$) has mex equal to the displayed symbol:
\begin{center}\small
\begin{tabular}{c|cccccccc}
$n$&0&1&2&3&4&5&6&7\\\hline
options&123&310&331&032&201&023&103&310\\
value&0&2&0&1&3&1&2&2
\end{tabular}

\begin{tabular}{c|cccccccc}
$n$&8&9&10&11&12&13&14&15\\\hline
options&132&210&221&023&301&032&102&210\\
value&0&3&0&1&2&1&3&3
\end{tabular}
\end{center}
The zero residues are $0,2\pmod 8$, giving least outcome period eight, whereas the least Grundy period is sixteen. This is not the ordinary sequence: its value at one is two, although no move is legal there. { The proof uses the ordinary initial conditions in Theorems~\ref{thm:gaps} and~\ref{thm:invariant}; the example shows that the circular recurrence alone is insufficient.}
\end{example}

\section{The graph interpretation of synchronization}\label{sec:residuegraph}
{The local reconstruction proof has a complementary graph interpretation. The phase is inherited from the root of a backward path, and in the periodic residue graph every directed cycle is synchronized, meaning that all sufficiently late lifts of its vertices have phase zero. We establish these additional structural properties here.}
\subsection{{Roots and phases}}

Let $\mathcal G_H$ be the directed graph on $H$ whose arcs are the high edges defined in Section~\ref{sec:high}. A root is a vertex of outdegree zero. Every backward path terminates because each edge decreases the heap size, and the high-predecessor rule makes the path unique.
For every $n<z$ in $H$, the {two-move game} has value two and no high predecessor. Moreover the $x$-option has value one and the $y$-option value zero: a value two requires both zero and one, and pairing excludes zero at the $x$-option. Thus every such vertex is a root of color zero. A nonzero phase can only be generated at a root at or beyond $z$.

For each $n\in H$, let $R(n)\in H$ denote the unique root reached by following the directed path from $n$ until it terminates, and let $\ell(n)\in\mathbb N_0$ denote the number of edges in this path. If $n$ is itself a root, then $R(n)=n$ and $\ell(n)=0$. Then
\begin{equation}\label{eq:parity}
 b(n)=2+(\ell(n)\bmod2),\qquad n\in H.
\end{equation}
Indeed, the root has value two and each edge interchanges the two high labels. Phase conservation also gives
\begin{equation}\label{eq:rootphase}
 \phi(n)=c(R(n)),\qquad b(n)=2+\big(c(n)\xor c(R(n))\big).
\end{equation}

\begin{theorem}[Exact new-phase root set]\label{thm:newroots}
Let $R_1=\{n\in H:n\text{ is a root and }c(n)=1\}$. Then
\begin{equation}\label{eq:rootset}
 R_1=(P+2x)\cap(P+x+y)\cap(P+z),
\end{equation}
and in particular $R_1\subseteq[z,\infty)$.
\end{theorem}
\begin{proof}
A high root has no high option. Since it is high, it has both a zero and a one option, and its $x$-option is one by pairing. If its color is one, its $y$-option cannot be zero. A high vertex has at least two legal options, hence $n\ge y$; its $y$-option must therefore be one. The required zero option must be the $z$-option, which is consequently legal. Thus the three option values, in move order $x,y,z$, are $(1,1,0)$. Pairing gives $n-2x\in P$ and $n-x-y\in P$, and the zero option gives $n-z\in P$. Conversely, membership in the triple intersection guarantees legal option values $(1,1,0)$ by pairing. The mex is two, there is no high option, and $c(n)=1$. This proves the identity.
\end{proof}

Set ${H_q}=\Z_q\setminus(A\cup(A+x))$. Pairing implies the two excluded sets are disjoint and ${H_q}$ consists exactly of the eventual high residues. Let $\Gamma_q$ have vertices ${H_q}$ and labeled arcs $r\xrightarrow{s}r-s$ whenever $s\in S$ and both endpoints lie in ${H_q}$. Arcs are counted by label even if two labels were to have coincident endpoints. Every finite configuration lifts to sufficiently large legal positions.
\begin{theorem}[No branching in the periodic high graph]\label{thm:nobranch}
Every vertex of $\Gamma_q$ has both outdegree and indegree at most one. { The underlying undirected graph (with opposite arcs identified as one edge) is bipartite, and each weakly connected component is an isolated vertex, a directed path, or an even directed cycle.}
\end{theorem}
\begin{proof}
Outdegree is at most one by Proposition~\ref{thm:high} applied to sufficiently large lifts. Let $r\in{H_q}$. Then both $r$ and $r-x$ are outside $A$. Lemma~\ref{lem:reverse} supplies moves $s,t\in S$ for which $r+s\in A$ and $r-x+t\in A$. The latter means $r+t\in A+x$. The sets $A$ and $A+x$ are disjoint, so $s\ne t$. Two of the three successor labels therefore lead to low residues, leaving at most one label that can give an incoming high arc at $r$. { The component classification follows from the two degree bounds. The coloring $c(r)=1-\ind_A(r-y)$ changes across every arc by Lemma~\ref{thm:color}, applied to sufficiently large lifts. Hence the underlying graph is bipartite and its cycles are even.}
\end{proof}

\begin{theorem}[{Cycle structure and synchronization}]\label{thm:sync}
Every directed cycle of $\Gamma_q$ contains a $y$- or $z$-edge, and all sufficiently large lifts of its vertices have phase zero.
\end{theorem}
\begin{proof}
An all-$x$ cycle would be a complete orbit of subtraction by $x$ in $\Z_q$, hence a congruence class modulo $d=\gcd(x,q)$. Since $d\mid x$, Theorem~\ref{thm:gaps} supplies infinitely many losing positions in that class, contradicting that the entire orbit is high. Thus a longer edge occurs. By Corollary~\ref{cor:zedge} or Theorem~\ref{thm:yedge}, its sufficiently large lifts have phase zero. Each cycle vertex reaches that edge by a fixed finite backward path; lifting sufficiently far into the tail and using phase conservation proves the assertion.
\end{proof}

\end{document}